\documentclass[12pt]{article}
\usepackage{tikz}
\usetikzlibrary{arrows}
\usepackage[framemethod=tikz]{mdframed}
\usepackage{wrapfig}
\usepackage{amsmath,amssymb}
\usepackage{type1cm}
\usepackage{amsthm}
\usepackage{mathrsfs}
\usepackage{mathtools}
\usepackage{enumerate}
\usepackage[all]{xy} 
\usepackage[vcentermath,enableskew]{youngtab}
\usepackage{ytableau}
\usepackage{diagbox}
\AtBeginDocument{%
   \def\MR#1{}
}
\let\originalthebibliography\thebibliography
\renewcommand{\thebibliography}[1]{%
  \originalthebibliography{#1}%
  \small
  \setlength{\itemsep}{2pt}%
  \setlength{\parsep}{0pt}%
  \setlength{\parskip}{0pt}%
}

\DeclareMathOperator{\SL}{SL}
\DeclareMathOperator{\GU}{GU}

\DeclareMathOperator{\ad}{ad}
\DeclareMathOperator{\Ad}{Ad}
\DeclareMathOperator{\Adm}{Adm}

\DeclareMathOperator{\supp}{supp}

\newcommand\F{\mathbb{F}}

\newcommand\Fq{\mathbb F_q}
\newcommand\aFq{\overline{\mathbb F}_q}
\newcommand\cA{\mathcal A}

\newcommand\Q{\mathbb Q}
\newcommand\R{\mathbb R}

\newcommand\J{\mathbb J}

\newcommand\Z{\mathbb Z}
\newcommand\tW{\tilde W}

\newcommand\tS{\tilde{\mathbb S}}
\newcommand\inv{\mathrm{inv}}

\newcommand\ld{\lambda}

\newcommand\vp{\varpi}
\newcommand\Y{X_*(T)}

\newcommand\la{\langle}
\newcommand\ra{\rangle}

\newcommand\muu{\underline{\mu}}

\theoremstyle{definition}
\newtheorem{theo}{Theorem}[section]
\newtheorem{prop}[theo]{Proposition}

\newtheorem{lemm}[theo]{Lemma}
\newtheorem{coro}[theo]{Corollary}
\newtheorem{exam}[theo]{Example}

\newtheorem{thm}{Theorem}[section]

\begin{document}
\title{The Bruhat--Tits stratification and the $\J$-stratifications of affine Deligne--Lusztig varieties}
\author{Ryosuke Shimada}
\date{}
\maketitle

\begin{abstract}
We prove a conjecture of Chen and Viehmann on basic affine Deligne--Lusztig varieties of Coxeter type.
More precisely, we show that the Bruhat--Tits stratification of G\"{o}rtz, He and Nie \cite{GHN24} coincides with the $\J$-stratification of Chen and Viehmann \cite{CV18} at arbitrary parahoric level.
We also compare the $\J$-stratification with a refinement introduced by the author in \cite{ShimadaJstrataI}.
\end{abstract}

\section{Introduction}
\label{introduction}
Let $F$ be a non-archimedean local field with finite residue field $\F_q$ of prime characteristic $p$, and let $L$ be the completion of the maximal unramified extension of $F$.
Let $\sigma$ denote the Frobenius automorphism of $L/F$.

Let $G$ be a connected reductive group over $F$.
We fix a $\sigma$-stable Iwahori subgroup $I$ of $G(L)$.
Let $\tW$ be the Iwahori--Weyl group of $G$ over $L$ and let $\tS$ denote the set of simple affine reflections corresponding to $I$.
We fix a subset $J\subseteq\tS$ such that $\sigma(J)=J$ and $W_J=\langle J\rangle$ is finite.
Let $P=P_J$ denote the corresponding standard parahoric subgroup of $G(L)$.

For $w\in\tW$ and $b\in G(L)$, the {\it affine Deligne--Lusztig variety} $X_w(b)$ is the locally closed reduced $\aFq$-subscheme of the affine flag variety $G(L)/I$ defined as
$$X_w(b)=\{gI\in G(L)/I\mid g^{-1}b\sigma(g)\in IwI\}.$$
Let $\mu$ be a conjugacy class of cocharacters of $G$ over an algebraic closure of $F$ and let $\Adm(\mu)\subseteq\tW$ denote the $\mu$-admissible set (cf.\ \S\ref{ADLV}).
Then the {\it closed affine Deligne--Lusztig variety} $X(\mu,b)_J$ is the closed reduced $\aFq$-subscheme of the partial affine flag variety $G(L)/P$ defined as
$$X(\mu,b)_J=\{gP\in G(L)/P\mid g^{-1}b\sigma(g)\in P\Adm(\mu)P\}.$$

Let $\tau$ be the unique element of length $0$ in $\Adm(\mu)$.
We denote a lift of $\tau$ to $G(L)$ by the same letter and its $\sigma$-centralizer by $\J_\tau$.
We often write $\J$ for $\J_\tau$.
The unique basic $\sigma$-conjugacy class $[b]$ such that $X(\mu,b)_J\ne\emptyset$ is $[\tau]$.

By the Rapoport--Zink uniformization theorem \cite{RZ96}, we can describe the basic loci of certain Shimura varieties in terms of Rapoport--Zink spaces.
Vollaard and Wedhorn \cite{VW11} studied the supersingular locus of the Shimura variety of $\GU(1,n-1)$ at an odd inert prime and gave a stratification of the reduced special fiber of the corresponding Rapoport--Zink space by classical Deligne--Lusztig varieties.
The index set and the closure relations between the strata are encoded in a Bruhat--Tits building.
Howard and Pappas \cite{HP14} gave a similar description in the $\GU(2,2)$-case.
In general, the perfection of the special fiber of a basic Rapoport--Zink space of parahoric level $P$ is isomorphic to $X(\mu,\tau)_J$.

Motivated by such examples, G\"{o}rtz and He \cite{GH15} introduced the notion of {\it Coxeter type} in their study of $X(\mu,\tau)_J$ at maximal parahoric level.
G\"{o}rtz, He and Nie \cite{GHN19} subsequently proved that if $(G,\mu)$ is {\it fully Hodge--Newton decomposable}, then $X(\mu,\tau)_J$ is naturally a disjoint union of (perfections of) classical Deligne--Lusztig varieties.
This is called the {\it weak Bruhat--Tits stratification} of $X(\mu,\tau)_J$.

In \cite{GHN24}, G\"{o}rtz, He and Nie classified the triples $(G,\mu,J)$ of Coxeter type at arbitrary parahoric level.
If $(G,\mu,J)$ is of Coxeter type, then $(G,\mu)$ is fully Hodge--Newton decomposable and the classical Deligne--Lusztig varieties appearing in the above stratification are associated with twisted Coxeter elements.
Moreover, the strata in each connected component of $G(L)/P$ are indexed by a subset of the simplices in the Bruhat--Tits building of $\J_\tau$.
We then drop the adjective ``weak'' and call this the {\it Bruhat--Tits stratification} of $X(\mu,\tau)_J$ (see \S\ref{BT-stratification}).

To explain the relation between the geometry of $X(\mu,\tau)_J$ and the Bruhat--Tits building of $\J_\tau$, Chen and Viehmann \cite{CV18} introduced the {\it $\J$-stratification}.
The $\J$-stratification gives a common generalization of several well-known stratifications.
In particular, Chen and Viehmann showed that in the $\GU(1,n-1)$-case, the $\J$-stratification coincides with the Bruhat--Tits stratification of Vollaard and Wedhorn.
More generally, they conjectured that if $(G,\mu,J)$ is of Coxeter type, then the Bruhat--Tits stratification of $X(\mu,\tau)_J$ coincides with the $\J$-stratification (see \cite[Conjecture 4.2]{CV18}).
G\"{o}rtz \cite{Gortz19} proved this conjecture at maximal parahoric level when the affine Dynkin diagram of $G$ (over $L$) is connected.
The main purpose of this paper is to prove the conjecture in full generality.

We now recall the definition of the $\J$-stratification.
Two points $gP,hP\in X(\mu,\tau)_J$ belong to the same {\it coarse $\J$-stratum} if and only if $Pj^{-1}gP=Pj^{-1}hP$ for all $j\in\J_\tau$.
The coarse $\J$-stratification is the obvious generalization of the one defined by Chen and Viehmann \cite{CV18} at hyperspecial level.
In \cite{ShimadaJstrataI}, the author introduced a refinement of the $\J$-stratification.
Two points $gP,hP\in X(\mu,\tau)_J$ belong to the same {\it fine $\J$-stratum} if and only if $Ij^{-1}gP=Ij^{-1}hP$ for all $j\in\J_\tau$.
By the finiteness theorem of G\"{o}rtz \cite[Theorem 2.10]{Gortz19}, both coarse and fine $\J$-strata are locally closed.

\begin{thm}[cf.\ Theorem \ref{main theorem}]
\label{intro main}
If $(G,\mu,J)$ is of Coxeter type, then the Bruhat--Tits stratification of $X(\mu,\tau)_J$ coincides with the coarse and fine $\J$-stratifications.

More precisely, if $(G,\mu)$ is fully Hodge--Newton decomposable, then the following conditions are equivalent:
\begin{enumerate}[(i)]
\item $(G,\mu,J)$ is of Coxeter type;
\item The weak Bruhat--Tits stratification coincides with the fine $\J$-stratification of $X(\mu,\tau)_J$;
\item The weak Bruhat--Tits stratification coincides with the coarse $\J$-stratification of $X(\mu,\tau)_J$.
\end{enumerate}
\end{thm}

Thus the coarse and fine $\J$-stratifications coincide in the special case where $(G,\mu,J)$ is of Coxeter type.
We also have the following result.

\begin{thm}[cf.\ Theorem \ref{hyperspecial theorem}]
\label{intro comparison}
Assume that $G$ is absolutely simple and adjoint, $\muu$ is minuscule (in the \'echelonnage root system, see \S\ref{ADLV}) and $P$ is very special.
Then the coarse and fine $\J$-stratifications of $X(\mu,\tau)_J$ coincide.
\end{thm}

The conclusion can fail if any one of these four assumptions is omitted (see \S\ref{hyperspecial examples}).
Under the assumptions of Theorem \ref{intro comparison} with $G$ unramified, the author \cite{ShimadaJstrataI} gave a parametrization of the fine $\J$-strata with parahoric stabilizers in $\J_\tau$ and described their geometry.
Theorem \ref{intro comparison} shows that these results also apply to the coarse $\J$-strata.

In \S\ref{preliminaries}, we fix the notation and recall some basic facts.
In \S\ref{comparison} and \S\ref{hyperspecial}, we prove Theorems \ref{intro main} and \ref{intro comparison}, respectively.
We briefly explain the proof of Theorem \ref{intro main}.
Assume that $(G,\mu,J)$ is of Coxeter type.
As in \cite[\S3.3]{Gortz19}, it is easy to see that each Bruhat--Tits stratum is contained in a fine $\J$-stratum.
Moreover, we can compute the relative positions $Ij^{-1}gP$ for $j\in\J_\tau$ on each Bruhat--Tits stratum in terms of the Demazure product (cf.\ Lemma \ref{relative position}).
The Demazure product also played a key role in \cite{ShimadaJstrataI}.
It is then possible to separate distinct Bruhat--Tits strata by these relative positions.
We combine this with Lemma \ref{double coset}, which relates the coarse and fine $\J$-stratifications, to prove Theorem \ref{intro main}.
We also use Lemma \ref{double coset} in the proof of Theorem \ref{intro comparison}.

\textbf{Acknowledgments:}
This work was supported by JSPS KAKENHI Grant number JP26K16963.
This paper was written during a stay at UC Berkeley, which was supported by the JSPS Overseas Research Fellowship.
The author would like to thank the university and the host Sug Woo Shin for their hospitality.

OpenAI's ChatGPT was used to assist with mathematical discussion, language, and bibliographic searches.

\section{Preliminaries}
\label{preliminaries}
In this paper, we will often identify a (perfect) variety with its set of closed points.
\subsection{Notation}
\label{notation}
Let $F$ be a non-archimedean local field with finite residue field $\F_q$ of prime characteristic $p$, and let $L$ be the completion of the maximal unramified extension $F^{\mathrm{ur}}$ of $F$.
Let $\sigma$ denote the Frobenius automorphism of $L/F$ and $\aFq/\Fq$.
Let $G$ be a connected reductive group over $F$.
We fix a maximal $L$-split torus $S$ of $G$ defined over $F$ whose apartment $\cA$ in the reduced building of $G(L)$ contains a $\sigma$-stable alcove $\mathfrak a$, which we call the base alcove.
Let $T$ be the centralizer of $S$ and $I$ the Iwahori subgroup of $G(L)$ corresponding to $\mathfrak a$.
Then $T$ is a maximal torus in $G$.

The {\it Iwahori--Weyl group} $\tW=\tW_G$ is defined as the quotient $N_{G(L)}T(L)/T(L)_1$, where $T(L)_1$ is the unique parahoric subgroup of $T(L)$.
Let $W_0=N_{G(L)}T(L)/T(L)$ denote the finite Weyl group.
We choose a special vertex in the closure $\overline{\mathfrak a}$ and take the Weyl chamber containing $\mathfrak a$ to be the dominant chamber.
This choice of vertex gives the decomposition $\tW=X_*(T)_{\Gamma_0}\rtimes W_0$, where $\Gamma_0=\mathrm{Gal}(\overline{F}/F^{\mathrm{ur}})$.

We denote by $\Phi$ the \'echelonnage root system, i.e., the set of finite roots of the unique reduced affine root system attached to the relative affine root system of $G$ over $L$.
With the chosen special vertex as the origin, the walls of $\cA$ are precisely the hyperplanes $H_a=\{v\in\cA\mid\la\alpha,v\ra=k\}$ for $a=(\alpha,k)\in\Phi\times\Z$.

Let $W_a\subseteq\tW$ denote the affine Weyl group and $\tS$ the set of simple affine reflections corresponding to $\mathfrak a$.
Then $(W_a,\tS)$ is a Coxeter system.
Moreover, we can write the Iwahori--Weyl group as a semi-direct product $\tW=W_a\rtimes\Omega$, where $\Omega\subset\tW$ is the stabilizer of $\mathfrak a$.
We extend the length function $\ell$ and the Bruhat order $\le$ on the Coxeter group $W_a$ to $\tW$ in a natural way.
Then $\Omega$ is the subgroup of length $0$ elements.
For $w\in W_a$, let $\supp(w)$ denote the set of simple affine reflections occurring in a reduced expression of $w$.

We have
$$G(L)=\bigsqcup_{w\in\tW}IwI,$$
which is called the {\it Iwahori--Bruhat decomposition}.
Here and in the sequel, we denote a lift of $w\in\tW$ to $N_{G(L)}T(L)$ by the same letter.
For $J\subseteq\tS$, let $W_J$ denote the subgroup of $W_a$ generated by $J$ and let ${}^J\tW$ denote the set of minimal representatives of $W_J\backslash\tW$.
If $W_J$ is finite, we denote the corresponding standard parahoric subgroup by $P_J=\coprod_{u\in W_J}IuI$.

\subsection{Affine Deligne--Lusztig varieties}
\label{ADLV}
We fix a $\sigma$-stable subset $J\subseteq\tS$ such that $W_J$ is finite and set $P=P_J$.
Let $\pi=\pi_J$ denote the natural projection $G(L)/I\rightarrow G(L)/P$.
Let $\mu$ be a conjugacy class of cocharacters of $G$ over an algebraic closure of $F$.
Let $\mu_+\in X_*(T)$ be the dominant representative of $\mu$ and let $\muu$ denote its image in $X_*(T)_{\Gamma_0}$.
For $\ld\in X_*(T)_{\Gamma_0}$, let $\vp^\ld$ denote the corresponding element of $T(L)/T(L)_1\subseteq\tW$.
We use the convention that $\vp^\ld$ acts on $\cA$ by $v\mapsto v+\ld$, where $\ld$ on the right denotes its image in the translation space of $\cA$.
We define the {\it $\mu$-admissible set} by
$$\Adm(\mu)=\{w\in\tW\mid w\le \vp^{x(\muu)}\text{ for some }x\in W_0\}.$$
Let $\tau$ be the unique element of $\Omega$ such that $\Adm(\mu)\subseteq W_a\tau$.

For $w\in\tW$, the affine Deligne--Lusztig variety $X_w(\tau)$ in the affine flag variety is given by
$$X_w(\tau)=\{gI\in G(L)/I\mid g^{-1}\tau\sigma(g)\in IwI\}.$$
We also consider the affine Deligne--Lusztig variety
$$X(\mu,\tau)_J=\{gP\in G(L)/P\mid g^{-1}\tau\sigma(g)\in P\Adm(\mu)P\}.$$
Here we identify $G(L)/I$ and $G(L)/P$ with the sets of $\aFq$-valued points of the affine flag variety and the partial affine flag variety of level $J$, respectively.
We regard $X_w(\tau)$ as a locally closed reduced subscheme of the former and $X(\mu,\tau)_J$ as a closed reduced subscheme of the latter.
In the equal characteristic case, these affine Deligne--Lusztig varieties are schemes locally of finite type over $\aFq$.
In the mixed characteristic case, they are perfect schemes locally perfectly of finite type over $\aFq$.
See \cite{PR08}, \cite{Zhu17}, \cite{BS17} and \cite[Theorem 1.2]{HV20}.

Set ${}^J{\Adm}(\mu)=\Adm(\mu)\cap{}^J\tW$.
By \cite[\S3.4]{GH15} and \cite[\S6.2]{He16}, we have
$$X(\mu,\tau)_J=\bigsqcup_{w\in{}^J{\Adm}(\mu)}\pi(X_w(\tau)).$$
The subsets $\pi(X_w(\tau))$ are called the {\it EKOR (Ekedahl--Kottwitz--Oort--Rapoport)\linebreak strata} of $X(\mu,\tau)_J$.
The $\sigma$-centralizer of $\tau$
$$\J_\tau=\{j\in G(L)\mid j^{-1}\tau\sigma(j)=\tau\}$$
acts on $X_w(\tau)$ and $X(\mu,\tau)_J$ by left multiplication.
For any subset $D\subseteq\tW$, we set $D\cap\J_\tau=\{w\in D\mid\tau\sigma(w)\tau^{-1}=w\}$.
For $w\in\tW\cap\J_\tau$, we also denote by $w$ a lift in $N_{G(L)}T(L)\cap\J_\tau$ (such a lift exists by Lang's theorem for $T(L)_1$).
We have the Iwahori--Bruhat decomposition
$$\J_\tau=\coprod_{w\in\tW\cap\J_\tau}(I\cap\J_\tau)w(I\cap\J_\tau).$$

\subsection{The Bruhat--Tits stratification}
\label{BT-stratification}
In this subsection, we recall the Bruhat--Tits stratification from \cite{GH15} and \cite{GHN24}.
For $w\in W_a\tau$, let $\supp_\sigma(w)$ denote the smallest subset of $\tS$ stable under $\Ad(\tau)\circ\sigma$ which contains $\supp(w\tau^{-1})$.
We say that $w$ is a {\it $\sigma$-Coxeter element} if $w\tau^{-1}$ has a reduced expression $s_1\cdots s_r$ such that $s_1,\ldots,s_r$ lie in pairwise distinct $(\Ad(\tau)\circ\sigma)$-orbits.
We set
$${}^J{\Adm}(\mu)_0=\{w\in{}^J{\Adm}(\mu)\mid W_{\supp_\sigma(w)}\text{ is finite}\}.$$
By \cite[Theorem 2.2]{GHN24}, $(G,\mu)$ is {\it fully Hodge--Newton decomposable} if and only if
$$X(\mu,\tau)_J=\bigsqcup_{w\in{}^J{\Adm}(\mu)_0}\pi(X_w(\tau)).$$

Assume that $(G,\mu)$ is fully Hodge--Newton decomposable.
Let ${}^J\mathrm{Cox}(\mu)$ denote the set of $\sigma$-Coxeter elements in ${}^J{\Adm}(\mu)_0$.
As in \cite[Definition 2.4]{GHN24}, we say that $(G,\mu,J)$ is of {\it Coxeter type} if ${}^J\mathrm{Cox}(\mu)={}^J{\Adm}(\mu)_0$.

For $w\in{}^J{\Adm}(\mu)_0$, let $I(J,w,\sigma)$ denote the maximal $\Ad(w)\circ\sigma$-stable subset of $J$.
We set
$$P_w=P_{\supp_\sigma(w)\cup I(J,w,\sigma)},\qquad
Y(w)=\pi(X_w(\tau)\cap P_{\supp_\sigma(w)}/I).$$
By \cite[\S2.4]{GHN24}, we have
$$X(\mu,\tau)_J=\bigsqcup_{w\in{}^J{\Adm}(\mu)_0}
\bigsqcup_{j\in\J_\tau/(\J_\tau\cap P_w)}jY(w).$$
This is called the {\it weak Bruhat--Tits stratification} of $X(\mu,\tau)_J$.
Each $Y(w)$ is isomorphic to (the perfection of) a fine Deligne--Lusztig variety (see \cite[\S2.4]{GHN24}).

The following is due to G\"{o}rtz, He and Nie \cite[Proposition 2.8]{GHN24}.
\begin{prop}
\label{sigma-support}
Assume that $(G,\mu,J)$ is of Coxeter type and let $w,w'\in{}^J\mathrm{Cox}(\mu)$.
Then $w=w'$ if and only if $\supp_\sigma(w)=\supp_\sigma(w')$.
\end{prop}

In fact, if $(G,\mu,J)$ is of Coxeter type, $\J_\tau\cap P_w$ also determines $w$ by \cite[Corollary 2.9]{GHN24}.
Thus, the strata $jY(w)$ in each connected component of $G(L)/P$ are indexed by a subset of the simplices in the Bruhat--Tits building of $\J_\tau$.
We therefore drop the adjective ``weak'' and call this the {\it Bruhat--Tits stratification}.

\subsection{The $\J$-stratifications}
\label{J-stratification}
For any $g,h\in G(L)$, let $\inv(g,h)$ denote the relative position, i.e., the unique element in $\tW$ such that $g^{-1}h\in I\inv(g,h)I$.
Let ${}_J\inv_J(g,h)$ denote the image of $\inv(g,h)$ under the natural projection $\tW\rightarrow W_J\backslash\tW/W_J$.
We assign to an element $gP\in G(L)/P$ the function
$$\bar f_g\colon\J_\tau\rightarrow W_J\backslash\tW/W_J,\quad j\mapsto{}_J\inv_J(j,g).$$
For $\bar f=\bar f_g$, we set
$$S_{\bar f}\coloneqq\{hP\in G(L)/P\mid \bar f_h=\bar f\}=\bigcap_{j\in\J_\tau}jP\bar f(j)P/P.$$
We call each $S_{\bar f}$ a {\it coarse $\J$-stratum}.
The coarse $\J$-stratification is (the obvious generalization of) the one defined by Chen--Viehmann \cite{CV18}.

Let $G_{\ad}$ be the adjoint group of $G$ and let $I_{\ad}$ be the Iwahori subgroup of $G_{\ad}(L)$ corresponding to $\mathfrak a$.
Let $P_{\ad}\supset I_{\ad}$ be the standard parahoric subgroup corresponding to $J$.
We denote by $g_{\ad}$ the image of $g\in G(L)$ in $G_{\ad}(L)$ and by $\J_{\tau_{\ad}}$ the $\sigma$-centralizer of $\tau_{\ad}$ in $G_{\ad}(L)$.
For $gP\in G(L)/P$, let $\bar f_{g_{\ad}}\colon\J_{\tau_{\ad}}\to W_J\backslash\tW_{G_{\ad}}/W_J$ be the function given by $\bar f_{g_{\ad}}(j)={}_J\inv_J(j,g_{\ad})$.
Let $\kappa_G\colon G(L)\to\pi_1(G)_{\Gamma_0}$ denote the Kottwitz homomorphism.
For $(\kappa,\bar f)=(\kappa_G(g),\bar f_{g_{\ad}})$, we set
$$S_{(\kappa,\bar f)}\coloneqq\{hP\in G(L)/P\mid \kappa_G(h)=\kappa,\ \bar f_{h_{\ad}}=\bar f\}.$$
We call each $S_{(\kappa,\bar f)}$ an {\it intermediate $\J$-stratum}.
The intermediate $\J$-stratifi\-cation is (the obvious generalization of) the one defined by Chen--Viehmann \cite[Remark 2.5]{CV18}.

Let $\inv_J(g,h)$ denote the image of $\inv(g,h)$ under the natural projection $\tW\rightarrow\tW/W_J$.
We assign to an element $gP\in G(L)/P$ the function
$$f_g\colon\J_\tau\rightarrow\tW/W_J,\quad j\mapsto\inv_J(j,g).$$
Note that $f_g$ is constant on cosets $j(I\cap\J_\tau)$.
For $f=f_g$, we set
$$S_f\coloneqq\{hP\in G(L)/P\mid f_h=f\}=\bigcap_{j\in\J_\tau}jIf(j)P/P.$$
We call each $S_f$ a {\it fine $\J$-stratum}.
The fine $\J$-stratification is (the obvious generalization of) the one defined by the author \cite{ShimadaJstrataI}.

By \cite[Theorem 2.10]{Gortz19}, the strata $S_{\bar f}$, $S_{(\kappa,\bar f)}$ and $S_f$ are locally closed in $G(L)/P$.
We obtain the coarse, intermediate and fine $\J$-stratifications of $X(\mu,\tau)_J$ by intersecting $X(\mu,\tau)_J$ with the strata $S_{\bar f}$, $S_{(\kappa,\bar f)}$ and $S_f$, respectively.
Thus $gP,hP\in X(\mu,\tau)_J$ belong to the same coarse (resp.\ fine) $\J$-stratum if and only if $Pj^{-1}gP=Pj^{-1}hP$ (resp.\ $Ij^{-1}gP=Ij^{-1}hP$) for all $j\in\J_\tau$.
Similarly, $gP,hP\in X(\mu,\tau)_J$ belong to the same intermediate $\J$-stratum if and only if $\kappa_G(g)=\kappa_G(h)$ and $P_{\ad}j^{-1}g_{\ad}P_{\ad}=P_{\ad}j^{-1}h_{\ad}P_{\ad}$ for all $j\in\J_{\tau_{\ad}}$.

\begin{lemm}
\label{refinement}
The fine $\J$-stratification is a refinement of the intermediate $\J$-stratifi\-cation, which in turn is a refinement of the coarse $\J$-stratification.
In other words, for $gP,hP\in G(L)/P$, we have
$$f_g=f_h\quad\Longrightarrow\quad (\kappa_G(g),\bar f_{g_{\ad}})=(\kappa_G(h),\bar f_{h_{\ad}})\quad\Longrightarrow\quad \bar f_g=\bar f_h.$$
\end{lemm}

The proof of the second implication is essentially the same as in \cite[Lemma 2.4]{CV18}.

\begin{proof}
Assume that $f_g=f_h$.
Since $f_g(1)=f_h(1)$, we have $IgP=IhP$ and hence $\kappa_G(g)=\kappa_G(h)$ as $P\subseteq\ker\kappa_G$.
Let $j\in\J_{\tau_{\ad}}$.
We may take $k\in\ker\kappa_G$ such that $k\mathfrak a=j\mathfrak a$.
As $\tau\sigma$ fixes both $\mathfrak a$ and $j\mathfrak a$, the element $k^{-1}\tau\sigma(k)\tau^{-1}$ stabilizes $\mathfrak a$ and hence lies in $I$.
By Lang's theorem for $I$, there exists $i\in I$ such that $i^{-1}\tau\sigma(i)\tau^{-1}=k^{-1}\tau\sigma(k)\tau^{-1}$.
Thus $ki^{-1}\in\J_\tau$ and $ki^{-1}\mathfrak a=j\mathfrak a$.
We may therefore assume that $k\in\ker\kappa_G\cap\J_\tau$.

Since $f_g(k)=f_h(k)$, we have $Ik^{-1}gP=Ik^{-1}hP$ and hence $I_{\ad}k_{\ad}^{-1}g_{\ad}P_{\ad}=I_{\ad}k_{\ad}^{-1}h_{\ad}P_{\ad}$.
As $k_{\ad}^{-1}j$ stabilizes $\mathfrak a$, it normalizes $I_{\ad}$.
By multiplying on the left by $j^{-1}k_{\ad}$, we obtain $I_{\ad}j^{-1}g_{\ad}P_{\ad}=I_{\ad}j^{-1}h_{\ad}P_{\ad}$.
In particular, $\bar f_{g_{\ad}}(j)=\bar f_{h_{\ad}}(j)$, which proves the first implication.

Next, assume that $\kappa_G(g)=\kappa_G(h)$ and $\bar f_{g_{\ad}}=\bar f_{h_{\ad}}$.
Let $j\in\J_\tau$ and set $x=\inv(j,g)$ and $y=\inv(j,h)$.
Since $\kappa_G(g)=\kappa_G(h)$, we have $\kappa_G(j^{-1}g)=\kappa_G(j^{-1}h)$, i.e., $xW_a=yW_a$.
On the other hand, since $j_{\ad}\in\J_{\tau_{\ad}}$, we have $\bar f_{g_{\ad}}(j_{\ad})=\bar f_{h_{\ad}}(j_{\ad})$.
The images of $x$ and $y$ in $\tW_{G_{\ad}}$ are $\inv(j_{\ad},g_{\ad})$ and $\inv(j_{\ad},h_{\ad})$, respectively.
Thus $x$ and $uyv$ have the same image in $\tW_{G_{\ad}}$ for some $u,v\in W_J$.
Since $W_J\subseteq W_a$, we have $x(uyv)^{-1}\in W_a$.
The natural map $\tW\to\tW_{G_{\ad}}$ is injective on $W_a$, so $x=uyv$.
Hence $\bar f_g(j)=\bar f_h(j)$, as desired.
\end{proof}

The proof of Lemma \ref{refinement} also gives the following corollary.
\begin{coro}
\label{fine adjoint}
Let $gP,hP\in G(L)/P$.
Then $f_g=f_h$ if and only if $\kappa_G(g)=\kappa_G(h)$ and $f_{g_{\ad}}=f_{h_{\ad}}$.
\end{coro}

\subsection{Demazure product}
\label{Demazure}
Let $\le$ denote the Bruhat order on $\tW$.
By \cite[Lemma 1]{He09b}, for any $x,y\in \tW$, the sets $\{x'y'\mid x'\le x, y'\le y\}$, $\{xy'\mid y'\le y\}$ and $\{x'y\mid x'\le x\}$ each contain a unique maximal element, and these maximal elements coincide.
We denote this common element by $x\ast y$ and we call it the {\it Demazure product} of $x$ and $y$.
Moreover, $(\tW,\ast)$ is a monoid, and the Demazure product is determined by
the following two rules:
\begin{itemize}
\item $x\ast y=xy$ if $x,y\in \tW$ such that $\ell(xy)=\ell(x)+\ell(y)$;
\item $s\ast y=y$ if $s\in \tS,\ y\in \tW$ such that $sy<y$.
\end{itemize}
Using the Demazure product, we may write $\overline{IxIyI}=\overline{I(x\ast y)I}$.

For $w\in\tW$ and $y\in\tW/W_J$, we denote by $w\ast y$ the image of $w\ast u$ in $\tW/W_J$, where $u$ is the minimal representative of $y$.
Since $w\ast(uv)=(w\ast u)\ast v\in(w\ast u)W_J$ for $v\in W_J$, this defines a left action of $(\tW,\ast)$ on $\tW/W_J$.
Moreover, we have $\overline{IwIyP/P}=\overline{I(w\ast y)P/P}$.

\section{Comparison of the stratifications}
\label{comparison}
Recall that $P=P_J$ with $\sigma(J)=J$.
For $w\in{}^J{\Adm}(\mu)_0$, we write $K=\supp_\sigma(w)$ and denote the longest element of $W_K$ by $w_K$.
We equip $\tW/W_J$ with the Bruhat order defined via minimal (or, equivalently, maximal) representatives.
For $x,y\in\tW$, we have $xW_J\le yW_J$ if $x\le y$.
The equality in the following lemma is essentially due to G\"{o}rtz \cite[\S3.3]{Gortz19}.
\begin{lemm}
\label{relative position}
Assume that $(G,\mu)$ is fully Hodge--Newton decomposable.
Let $w\in{}^J{\Adm}(\mu)_0$.
Then for any $gP\in Y(w)$ and $j\in\J_\tau$, we have
$$f_g(j)\le(\inv(j,1)\ast w_K)W_J,$$
with equality if $w$ is a $\sigma$-Coxeter element.
\end{lemm}
\begin{proof}
We may assume that $gI\in X_w(\tau)\cap P_K/I$.
Let $u$ be the minimal representative of $\inv(j,1)W_K$.
Since $w_K$ is the longest element of $W_K$, we have
$$\inv(j,1)\ast w_K=u\ast w_K=uw_K.$$
Since $\inv(j,1)\in\tW\cap\J_\tau$ and $K$ is stable under $\Ad(\tau)\circ\sigma$, the minimality of $u$ implies that $u\in\tW\cap\J_\tau$.
By the Iwahori--Bruhat decomposition of $\J_\tau$, we may write $j^{-1}=iuh$ with $i\in I\cap\J_\tau$ and $h\in P_K\cap\J_\tau$.
Then $hgI\in X_w(\tau)\cap P_K/I$.
Set $v=\inv(1,hg)\in W_K$.
Since $u$ is minimal in $uW_K$, we have $j^{-1}g\in IuIvI=IuvI$ and hence
$$f_g(j)=uvW_J\le uw_KW_J=(\inv(j,1)\ast w_K)W_J.$$

Assume that $w$ is a $\sigma$-Coxeter element.
By \cite[\S2.4]{GHN24}, $X_w(\tau)\cap P_K/I$ is (the perfection of) the classical Deligne--Lusztig variety attached to the twisted Coxeter element $w\tau^{-1}\in W_K$ for the Frobenius $\Ad(\tau)\circ\sigma$.
Hence by a result of Lusztig \cite[Corollary 2.5]{Lusztig76} (see also \cite[Proposition 1.1]{Gortz19}), we have $X_w(\tau)\cap P_K/I\subseteq Iw_KI/I$.
Thus $v=w_K$, as desired.
\end{proof}

Let $e$ denote the barycenter of $\mathfrak a$ in the reduced apartment.

\begin{lemm}
\label{double coset}
Let $gP,hP\in G(L)/P$ such that $\bar f_g=\bar f_h$.
Write $f_g(1)=xW_J$ with $x\in\tW$.
Assume that there exists a rational point $e'\in x\overline{\mathfrak a}$ fixed by $\tau\sigma$.
Then $f_g(1)\le f_h(1)$.
\end{lemm}
\begin{proof}
Since $\tau\sigma$ fixes both rational points $e$ and $e'$, we may choose a sufficiently large $m\in\Z_{>0}$ such that $\eta=m(e'-e)\in X_*(T)_{\Gamma_0}$ and $\vp^\eta\in W_a\cap\J_\tau$.
For $v\in W_J$, set $z=v\vp^\eta$.
Let $H_a$ be a wall separating $e$ and $xe$, where $a=(\alpha,k)\in\Phi\times\Z$.
We may assume that $\la\alpha,xe\ra<k<\la\alpha,e\ra$ since $H_{-a}=H_a$.
As $e'\in x\overline{\mathfrak a}$, we have $\la\alpha,e'\ra\le k$.
Thus $\la\alpha,z^{-1}e\ra=\la\alpha,v^{-1}e\ra+m\la\alpha,e-e'\ra>k$ for $m$ sufficiently large.
Since $W_J$ and the set of walls separating $e$ and $xe$ are finite, we may choose $m$ so that this inequality holds simultaneously for all pairs $(v,H_a)$.
Hence $z^{-1}e$ and $e$ lie on the same side of every wall separating $e$ and $xe$.
Thus $\ell(zx)=\ell(z)+\ell(x)$.

Now let $z$ and $y$ be the maximal representatives of $W_J\vp^\eta$ and $f_h(1)$, respectively.
Since $g\in IxP$ and $h\in IyP$, we have
$$IzxP=IzgP\subseteq P\vp^\eta gP=P\vp^\eta hP\subseteq P\vp^\eta IyP.$$
By the choice of $z$ and $y$, we have $zx\le z\ast y$.
As $\ell(zx)=\ell(z)+\ell(x)$, it follows from \cite[\S2.1 (6)]{HL15} that $x\le y$.
Hence $f_g(1)\le f_h(1)$.
\end{proof}

The implication (i) $\Rightarrow$ (iv) in the following theorem was conjectured by Chen and Viehmann \cite[Conjecture 4.2]{CV18}.
\begin{theo}
\label{main theorem}
Assume that $(G,\mu)$ is fully Hodge--Newton decomposable.
The following conditions are equivalent:
\begin{enumerate}[(i)]
\item $(G,\mu,J)$ is of Coxeter type;
\item The weak Bruhat--Tits stratification coincides with the fine $\J$-stratification of $X(\mu,\tau)_J$;
\item The weak Bruhat--Tits stratification coincides with the intermediate $\J$-stratifi\-cation of $X(\mu,\tau)_J$;
\item The weak Bruhat--Tits stratification coincides with the coarse $\J$-stratification of $X(\mu,\tau)_J$.
\end{enumerate}
In particular, if $(G,\mu,J)$ is of Coxeter type, then the Bruhat--Tits stratification of $X(\mu,\tau)_J$ coincides with the coarse, intermediate and fine $\J$-stratifications.
\end{theo}
\begin{proof}
We first show that (i) implies (ii), (iii) and (iv).
Assume (i).
By Lemma \ref{relative position}, $f_g$ is independent of the choice of $gP\in Y(w)$ for each $w\in{}^J\mathrm{Cox}(\mu)$.
Since $f_{j_0g}(j)=f_g(j_0^{-1}j)$ for $j_0,j\in\J_\tau$, each Bruhat--Tits stratum $j_0Y(w)$ is contained in a fine $\J$-stratum.
Thus, by Lemma \ref{refinement}, it suffices to prove that (i) implies (iv).

Let $w,w'\in{}^J\mathrm{Cox}(\mu)$, $gP\in Y(w)$, $g'P\in Y(w')$ and $j_0\in\J_\tau$.
Assume that $\bar f_g=\bar f_{j_0g'}$.
We have seen that $\bar f_g$ depends only on the Bruhat--Tits stratum containing $gP$.
We need to show that $Y(w)=j_0Y(w')$.
Write $K'=\supp_\sigma(w')$.
By symmetry, we may assume that $|K|\le |K'|$.
Let $u$ be the minimal representative of $\inv(1,j_0)W_{K'}$.
By Lemma \ref{relative position}, we have $f_g(1)=w_KW_J$ and $f_{j_0g'}(1)=uw_{K'}W_J$.
Since $\inv(1,j_0)\in\tW\cap\J_\tau$ and $K'$ is stable under $\Ad(\tau)\circ\sigma$, we have $u\in\tW\cap\J_\tau$.
Thus $uw_{K'}e$ is fixed by $\tau\sigma$.
By Lemma \ref{double coset} with $e'=uw_{K'}e$, we have $f_{j_0g'}(1)\le f_g(1)$, i.e., $uw_{K'}W_J\le w_KW_J$.
Hence $uw_{K'}\in W_KW_J$ and $u\in W_a$.
Since $w'\tau^{-1}\le w_{K'}\le w_{K'}u^{-1}\in W_JW_K$, it follows that $w'\tau^{-1}\in W_JW_K$.
As $w'\tau^{-1}\in{}^J\tW$, we have $w'\tau^{-1}\in W_K$ and hence $K'\subseteq K$.
Since $|K|\le |K'|$, we obtain $K=K'$.
Hence $w=w'$ by Proposition \ref{sigma-support}.

It remains to show that $j_0\in P_w$.
Let $s\in\supp(u)\setminus K$.
Since $w\tau^{-1}s\le w_Ku^{-1}$ and $uw_K\in W_KW_J$, we have $w\tau^{-1}s\in W_JW_K\setminus W_K$.
Thus there exists $t\in J$ such that $tw\tau^{-1}s<w\tau^{-1}s$.
Since $w\tau^{-1}\in{}^J\tW$, we have $tw\tau^{-1}=w\tau^{-1}s$.
As $s\notin K$, we obtain $t=s$ by comparing the supports.
Thus each element of $\supp(u)\setminus K$ lies in $J$ and commutes with $w\tau^{-1}$.
Since $\supp(u)\setminus K$ is stable under $\Ad(\tau)\circ\sigma$, it is also stable under $\Ad(w)\circ\sigma$ and hence contained in $I(J,w,\sigma)$.
Hence $\inv(1,j_0)\in uW_K\subseteq W_{K\cup I(J,w,\sigma)}$, i.e., $j_0\in P_w$.
Thus $Y(w)=j_0Y(w')$, which proves (i) $\Rightarrow$ (iv).

Assume that $(G,\mu,J)$ is not of Coxeter type.
Take $w\in{}^J{\Adm}(\mu)_0\setminus{}^J\mathrm{Cox}(\mu)$ of minimal length and write $w\tau^{-1}=w'\tau^{-1}s$ with $s\in\tS$ and $\ell(w')=\ell(w)-1$.
Then $w'<w$ and $tw'>w'$ for all $t\in J$, so $w'\in{}^J{\Adm}(\mu)_0$.
By minimality, $w'\in{}^J\mathrm{Cox}(\mu)$.
Moreover, $s\in K'=\supp_\sigma(w')$ since $w$ is not a $\sigma$-Coxeter element.
Hence $K=K'$.

Since $w'<w$, we have $Y(w')\subseteq\overline{Y(w)}$ by the closure relations for the weak Bruhat--Tits stratification \cite[\S2.4]{GHN24}.
Fix $g'P\in Y(w')$.
By \cite[Theorem 2.10]{Gortz19}, only finitely many fine $\J$-strata meet $Y(w)$.
Thus there exists $gP\in Y(w)$ such that $g'P\in\overline{Y(w)\cap S_{f_g}}$.
For $j\in\J_\tau$, let $u$ be the minimal representative of $\inv(j,1)W_K$.
Since $j^{-1}g'P\in\overline{j^{-1}S_{f_g}}\subseteq\overline{If_g(j)P/P}$, we have $f_{g'}(j)\le f_g(j)$.
Together with Lemma \ref{relative position}, this gives
$$uw_KW_J=f_{g'}(j)\le f_g(j)\le uw_KW_J.$$
Thus $f_g=f_{g'}$.
The points $gP$ and $g'P$ belong to the same fine $\J$-stratum and hence, by Lemma \ref{refinement}, to the same intermediate and coarse $\J$-strata.
Since $Y(w)$ and $Y(w')$ are distinct weak Bruhat--Tits strata, (ii), (iii) and (iv) all fail.
This finishes the proof.
\end{proof}

\section{The $\J$-stratifications at very special level}
\label{hyperspecial}
From now on, we assume that $G$ is quasi-split over $F$.

\subsection{The comparison theorem}
\label{hyperspecial comparison}
We say that $\muu$ is {\it minuscule} if $|\la\alpha,\muu\ra|\le 1$ for all $\alpha\in\Phi$.
The parahoric subgroup $P=P_J$ is called {\it very special} if it corresponds to a $\sigma$-stable special vertex in the reduced building of $G(L)$.
Since $\sigma(J)=J$, $P$ is very special if and only if the natural projection $\tW\to W_0$ induces an isomorphism $W_J\xrightarrow{\sim}W_0$.

\begin{theo}
\label{hyperspecial theorem}
Assume that $G$ is absolutely simple and adjoint, $\muu$ is minuscule and $P$ is very special.
Then the coarse and fine $\J$-stratifications of $X(\mu,\tau)_J$ coincide.
\end{theo}
\begin{proof}
If $G$ is split of type $A_{n-1}$, the two stratifications coincide by the same argument as for $\mathrm{GL}_n$ in \cite[\S4.1]{ShimadaJstrataI}.
We may thus assume that $G$ is not of type $A_{n-1}$.

Since $G$ is adjoint, $\Y_{\Gamma_0}$ is torsion-free.
We take the special vertex in \S\ref{notation} to be the vertex corresponding to $P$.
With this vertex as the origin, we identify $\cA$ with $\Y_{\Gamma_0}\otimes_\Z\R$.
Then $W_J=W_0$ and we identify $\tW/W_0$ with $\Y_{\Gamma_0}$ by sending $\vp^\ld w$ to $\ld$ for $w\in W_0$.
Since $\muu$ is minuscule, we have $\muu=\tau(0)$.
Thus $\vp^{\muu}W_0=\tau W_0$ and hence $W_0\Adm(\mu)W_0=W_0\tau W_0$.

Let $gP,hP\in X(\mu,\tau)_J$ such that $\bar f_g=\bar f_h$.
It suffices to show that $f_g(1)=f_h(1)$.
Set $\ld=f_g(1)$.
We may assume that $g\in I\vp^\ld I$.
Set $w=\inv(g,\tau\sigma(g))\in W_0\tau W_0$.
Since $\tau\sigma(g)\in I\vp^\ld IwI$, we have $\vp^{-\ld}\tau\sigma(\vp^\ld)\le w$.
Thus $\vp^{-\ld}\tau\sigma(\vp^\ld)\in W_0\tau W_0$, i.e., $\tau\sigma(\ld)-\ld\in W_0\muu$.
Let $\ld^\circ\in\Y_{\Gamma_0}\otimes_\Z\Q$ denote the average of the $\tau\sigma$-orbit of $\ld$.
For each $i\geq 0$, the difference $(\tau\sigma)^{i+1}(\ld)-(\tau\sigma)^i(\ld)$ is minuscule.
Since $G$ is not of type $A_{n-1}$, $\tau\sigma$ has order at most $4$ on $\cA$.
Hence $|\la\alpha,\ld-\ld^\circ\ra|\le 1$ for all $\alpha\in\Phi$.

Since $\la\alpha,\ld\ra\in\Z$ for all $\alpha\in\Phi$, there is no wall that strictly separates $\ld$ and $\ld^\circ$.
Thus $\ld^\circ\in x\overline{\mathfrak a}$ for some $x\in\vp^\ld W_0$.
By Lemma \ref{double coset} with $e'=\ld^\circ$, we have $f_g(1)\le f_h(1)$.
By symmetry, we obtain $f_g(1)=f_h(1)$.
\end{proof}

\begin{coro}
\label{finer invariant}
Assume that the absolute root system of $G$ is irreducible, $\muu$ is minuscule and $P$ is very special.
Then the intermediate and fine $\J$-stratifications of $X(\mu,\tau)_J$ coincide.
\end{coro}
\begin{proof}
By Corollary \ref{fine adjoint}, we have $f_g=f_h$ if and only if $\kappa_G(g)=\kappa_G(h)$ and $f_{g_{\ad}}=f_{h_{\ad}}$.
Thus the assertion follows from Theorem \ref{hyperspecial theorem}.
\end{proof}

\subsection{Examples}
\label{hyperspecial examples}
We give an example for each of the assumptions in Theorem \ref{hyperspecial theorem} to show that it cannot be omitted.
In the following examples, $G$ is unramified, so that very special parahoric subgroups are precisely the hyperspecial subgroups.
We identify $\mu$ with its dominant representative $\mu_+=\muu$.
We use the same identification $\tW/W_0=\Y$ as in the proof of Theorem \ref{hyperspecial theorem} when $P$ is hyperspecial.

\begin{lemm}
\label{Demazure product}
Let $y,y'\in\tW/W_J$ be distinct elements such that
$$W_J(w\ast y)=W_J(w\ast y')\quad\text{for all }w\in\tW\cap\J_\tau.$$
Then there exist $gP\in IyP/P$ and $hP\in Iy'P/P$ such that $\bar f_g=\bar f_h$ (and $f_g\ne f_h$).
\end{lemm}
\begin{proof}
By \cite[Theorem 2.10]{Gortz19}, $IyP/P$ is a finite union of fine $\J$-strata.
Since $IyP/P$ is irreducible, we may take $gP\in IyP/P$ such that $S_{f_g}$ is open and dense in $IyP/P$.
For each $j\in\J_\tau$, the $I$-orbit $Ij^{-1}S_{f_g}=If_g(j)P/P$ is open and dense in $Ij^{-1}IyP/P$.
Hence $f_g(j)=\inv(j,1)\ast y$ for all $j\in\J_\tau$ (cf.\ \S\ref{Demazure}).
Similarly, we may take $hP\in Iy'P/P$ such that $f_h(j)=\inv(j,1)\ast y'$ for all $j\in\J_\tau$.
For each $j\in\J_\tau$, we have $\bar f_g(j)=\bar f_h(j)$ by the assumption with $w=\inv(j,1)\in\tW\cap\J_\tau$, as desired.
\end{proof}

We will use the following criterion to verify the equality in Lemma \ref{Demazure product}.
\begin{lemm}
\label{Demazure criterion}
Let $y\in\tW/W_J$ and let $s\in\tS$ be such that $\omega s\omega^{-1}\in W_J$ for all $\omega\in\Omega\cap\J_\tau$.
Set $y'=sy$ and let $\mathscr O_s$ be the $(\Ad(\tau)\circ\sigma)$-orbit of $s$.
Assume that $t\ast y=y$ and $t\ast y'=y'$ for all $t\in\tS\setminus \mathscr O_s$.
Then $W_J(w\ast y)=W_J(w\ast y')$ for all $w\in\tW\cap\J_\tau$.
\end{lemm}
\begin{proof}
For $w\in\tW\cap\J_\tau$, let $u$ be the minimal representative of $wW_{\tS\setminus \mathscr O_s}$.
Then $u\in\tW\cap\J_\tau$ by uniqueness.
Since $u^{-1}w\in W_{\tS\setminus \mathscr O_s}$ and $\ell(w)=\ell(u)+\ell(u^{-1}w)$, we have $w\ast y=u\ast y$ and $w\ast y'=u\ast y'$.
If $\ell(u)=0$, then $u\in\Omega\cap\J_\tau$ and hence $usu^{-1}\in W_J$.
Thus $W_Juy'=W_Jusy=W_Juy$.
If $\ell(u)>0$, then $\{t\in\tS\mid ut<u\}$ is a nonempty $(\Ad(\tau)\circ\sigma)$-stable subset of $\mathscr O_s$, hence equal to $\mathscr O_s$.
In particular, $u\ast s=u$.
Since $s\ast y=s\ast y'$, we have $u\ast y=u\ast(s\ast y)=u\ast(s\ast y')=u\ast y'$.
\end{proof}

In the following examples, we follow Bourbaki \cite[Chapitre VI \S4]{Bourbaki68} for the numbering of the finite simple reflections $s_i$ and the fundamental coweights $\omega_i^\vee$.
We denote the remaining simple affine reflection by $s_0$.

\begin{exam}[The assumption that $G$ is adjoint]
\label{not adjoint}
Let $G=\SL_{14}/\boldsymbol{\mu}_7$ be split, where $\boldsymbol{\mu}_7$ is the central subgroup scheme of seventh roots of unity.
Thus $G$ is of type $A_{13}$ and is not adjoint.
Let $\mu=\omega_6^\vee$ and let $P$ be hyperspecial.
We identify $\Y$ with the subgroup of $\Z^{14}/\Z(1,\ldots,1)$ consisting of the elements whose entries have even sum.
Let $\omega$ be the length $0$ element for $\mathrm{PGL}_{14}$ given by $\omega(x_1,\ldots,x_{14})=(x_{14}+1,x_1,\ldots,x_{13})$.
Then $\Omega=\langle\omega^2\rangle$ and $\tau=\omega^6$.

Let $e_1,\ldots,e_{14}$ be the standard basis of $\Z^{14}$.
Set $\ld=e_1+e_3+e_5+e_7$ and $\ld'=e_1+e_4+e_5+e_7$.
We have $\ld'=s_3\ld$ and $\omega^{2i}s_3\omega^{-2i}\in W_0$ for all $i\in\Z$.
The $\Ad(\tau)$-orbit of $s_3$ is $\{s_1,s_3,s_5,s_7,s_9,s_{11},s_{13}\}$.
For each even $i$, we have $s_i\ast\ld=\ld$ and $s_i\ast\ld'=\ld'$.
Hence $W_0(w\ast\ld)=W_0(w\ast\ld')$ for all $w\in\tW\cap\J_\tau$ by Lemma \ref{Demazure criterion}.

Set $K=\{s_{12},s_{13},s_0,s_1,s_2\}$.
Since $\omega^4(0)=e_1+e_2+e_3+e_4$ and $\omega^4W_K\omega^{-4}=\langle s_2,\ldots,s_6\rangle$, both $I\vp^\ld P/P$ and $I\vp^{\ld'}P/P$ are contained in $\omega^4P_KP/P$.
Every element of $K$ commutes with every element of $\tau K\tau^{-1}=\{s_4,\ldots,s_8\}$.
Thus for $g\in\omega^4P_K$, we have
$$g^{-1}\tau\sigma(g)\in P_K\tau P_K=P_{\tau K\tau^{-1}}\tau P_{\tau^{-1}K\tau}\subseteq P\tau P,$$
where the last inclusion follows from $\tau^{-1}K\tau=\{s_6,\ldots,s_{10}\}$.
Hence $I\vp^\ld P/P$ and $I\vp^{\ld'}P/P$ are contained in $X(\mu,\tau)_J$.
By Lemma \ref{Demazure product}, the coarse and fine $\J$-stratifications do not coincide.
\end{exam}

\begin{exam}[The assumption that $\muu$ is minuscule]
\label{not minuscule}
Let $G=\mathrm{PGU}_3$ be the unramified quasi-split adjoint group of type ${}^2A_2$ and let $P$ be hyperspecial.
We identify $\Y$ with $\Z^3/\Z(1,1,1)$.
Then $\sigma(x_1,x_2,x_3)=(-x_3,-x_2,-x_1)$.
Let $\omega$ be the length $0$ element given by $\omega(x_1,x_2,x_3)=(x_3+1,x_1,x_2)$.
We take $\mu=3\omega_2^\vee$, so that $\tau=1$.
Since $\Omega=\langle\omega\rangle\cong\Z/3\Z$ and $\sigma(\omega)=\omega^{-1}$, we have $\Omega\cap\J_\tau=\{1\}$.

Set $\ld=(1,0,-1)$ and $\ld'=(0,1,-1)$.
We have $\ld'=s_1\ld$ and $\sigma(s_1)=s_2$.
Since $s_0\ld=0$ and $s_0\ld'=\ld'$, we have $s_0\ast\ld=\ld$ and $s_0\ast\ld'=\ld'$.
Hence $W_0(w\ast\ld)=W_0(w\ast\ld')$ for all $w\in\tW\cap\J_\tau$ by Lemma \ref{Demazure criterion}.

We have $\vp^\ld W_0=s_0W_0$ and $\vp^{\ld'}W_0=s_1s_0W_0$.
Moreover, $\vp^\mu=(s_0s_1s_2)^2$ is a reduced expression.
For $g\in Is_0I\cup Is_1s_0I$, we have
$$\inv(g,\sigma(g))\le (s_0s_1)\ast(s_2s_0)=s_0s_1s_2s_0\le\vp^\mu.$$
Thus $I\vp^\ld P/P$ and $I\vp^{\ld'}P/P$ are contained in $X(\mu,\tau)_J$.
By Lemma \ref{Demazure product}, the coarse and fine $\J$-stratifications do not coincide.
\end{exam}

\begin{exam}[The assumption that $G$ is absolutely simple]
\label{not absolutely simple}
Let $F'/F$ be unramified of degree $3$ and set $G=\operatorname{Res}_{F'/F}\mathrm{PGU}_3$, where $\mathrm{PGU}_3$ is the unramified quasi-split adjoint group of type ${}^2A_2$ over $F'$.
Let $\mu=(\omega_2^\vee,\omega_1^\vee,\omega_1^\vee)$ and let $P$ be hyperspecial.
We use the notation of Example \ref{not minuscule} for each factor, with $\theta$ in place of $\sigma$.
We identify the three factors so that $\sigma(w_1,w_2,w_3)=(\theta(w_3),w_1,w_2)$.
Then $\tau=(\omega^2,\omega,\omega)$.

Set $y=(\vp^\ld,1,1)W_0$ and $y'=(\vp^{\ld'},1,1)W_0$.
For $w=(w_1,w_2,w_3)\in\tW\cap\J_\tau$, we have $w_3=\omega^2w_1\omega^{-2}$, so $w_1=\omega^2\theta(w_3)\omega^{-2}=\theta(w_1)$.
Hence $W_0(w\ast y)=W_0(w\ast y')$ for all $w\in\tW\cap\J_\tau$ by Example \ref{not minuscule}.

Since $\omega^2=\omega^{-1}$ in $\tW$ and $\omega(\ld),\omega(\ld')\in W_0\omega_1^\vee$, we have
$$\inv(iy,\tau\sigma(iy)),\quad \inv(iy',\tau\sigma(iy'))\in W_0\vp^\mu W_0$$
for all $i\in I$.
Thus $IyP/P$ and $Iy'P/P$ are contained in $X(\mu,\tau)_J$.
By Lemma \ref{Demazure product}, the coarse and fine $\J$-stratifications do not coincide.
\end{exam}

\begin{exam}[The assumption that $P$ is very special]
\label{not hyperspecial}
Let $G$ be the unramified quasi-split adjoint group of type ${}^2D_4$ and let $\mu=\omega_4^\vee$.
We assume that $\sigma$ exchanges $s_3$ and $s_4$.
We take $J=\{s_0,s_1,s_3,s_4\}$.
Then $P$ is maximal but not special.
The automorphism $\Ad(\tau)\circ\sigma$ permutes the four elements of $J$ cyclically and fixes $s_2$.
Set $y=s_2W_J$ and $y'=s_1s_2W_J$.
Since $s_2$ and $s_1s_2$ are minimal representatives, $y\ne y'$.

We have $y'=s_1y$, and $\Omega\cap\J_\tau$ normalizes $W_J$.
Since $s_2y=W_J$ and $s_2y'=s_2s_1s_2W_J=s_1s_2s_1W_J=y'$, we have $s_2\ast y=y$ and $s_2\ast y'=y'$.
Hence $W_J(w\ast y)=W_J(w\ast y')$ for all $w\in\tW\cap\J_\tau$ by Lemma \ref{Demazure criterion}.

We have $\tau\sigma(s_1)\tau^{-1}=s_3$.
Moreover, $\vp^\mu=s_0s_2s_1s_3s_2s_0\tau$ is a reduced expression.
For $g\in Is_2I\cup Is_1s_2I$, we have
$$\inv(g,\tau\sigma(g))\le (s_2s_1)\ast(s_3s_2\tau)=s_2s_1s_3s_2\tau\le\vp^\mu.$$
Thus $IyP/P$ and $Iy'P/P$ are contained in $X(\mu,\tau)_J$.
By Lemma \ref{Demazure product}, the coarse and fine $\J$-stratifications do not coincide.
\end{exam}

\bibliographystyle{myamsplain}
\bibliography{reference}

\providecommand{\bysame}{\leavevmode\hbox to3em{\hrulefill}\thinspace}
\providecommand{\MR}{\relax\ifhmode\unskip\space\fi MR }
\providecommand{\MRhref}[2]{%
  \href{http://www.ams.org/mathscinet-getitem?mr=#1}{#2}
}
\providecommand{\href}[2]{#2}
\begin{thebibliography}{10}

\bibitem{BS17}
B.~Bhatt and P.~Scholze, \emph{Projectivity of the {W}itt vector affine
  {G}rassmannian}, Invent. Math. \textbf{209} (2017), no.~2, 329--423.
  \MR{3674218}

\bibitem{Bourbaki68}
N.~Bourbaki, \emph{\'el\'ements de math\'ematique. {F}asc. {XXXIV}. {G}roupes
  et alg\`ebres de {L}ie. {C}hapitre {IV}: {G}roupes de {C}oxeter et syst\`emes
  de {T}its. {C}hapitre {V}: {G}roupes engendr\'es par des r\'eflexions.
  {C}hapitre {VI}: syst\`emes de racines}, Actualit\'es Scientifiques et
  Industrielles [Current Scientific and Industrial Topics], vol. No. 1337,
  Hermann, Paris, 1968. \MR{240238}

\bibitem{CV18}
M.~Chen and E.~Viehmann, \emph{Affine {D}eligne-{L}usztig varieties and the
  action of {$J$}}, J. Algebraic Geom. \textbf{27} (2018), no.~2, 273--304.
  \MR{3764277}

\bibitem{Gortz19}
U.~G\"{o}rtz, \emph{Stratifications of affine {D}eligne-{L}usztig varieties},
  Trans. Amer. Math. Soc. \textbf{372} (2019), no.~7, 4675--4699. \MR{4009395}

\bibitem{GH15}
U.~G\"{o}rtz and X.~He, \emph{Basic loci of {C}oxeter type in {S}himura
  varieties}, Camb. J. Math. \textbf{3} (2015), no.~3, 323--353. \MR{3393024}

\bibitem{GHN19}
U.~G\"{o}rtz, X.~He, and S.~Nie, \emph{Fully {H}odge-{N}ewton decomposable
  {S}himura varieties}, Peking Math. J. \textbf{2} (2019), no.~2, 99--154.
  \MR{4060001}

\bibitem{GHN24}
U.~G\"ortz, X.~He, and S.~Nie, \emph{Basic loci of {C}oxeter type with
  arbitrary parahoric level}, Canad. J. Math. \textbf{76} (2024), no.~1,
  126--172. \MR{4687768}

\bibitem{HV20}
P.~Hamacher and E.~Viehmann, \emph{Finiteness properties of affine
  {D}eligne--{L}usztig varieties}, Doc. Math. \textbf{25} (2020), 899--910.

\bibitem{He09b}
X.~He, \emph{A subalgebra of 0-{H}ecke algebra}, J. Algebra \textbf{322}
  (2009), no.~11, 4030--4039. \MR{2556136}

\bibitem{He16}
\bysame, \emph{Kottwitz-{R}apoport conjecture on unions of affine
  {D}eligne-{L}usztig varieties}, Ann. Sci. \'{E}c. Norm. Sup\'{e}r. (4)
  \textbf{49} (2016), no.~5, 1125--1141. \MR{3581812}

\bibitem{HL15}
X.~He and T.~Lam, \emph{Projected {R}ichardson varieties and affine {S}chubert
  varieties}, Ann. Inst. Fourier (Grenoble) \textbf{65} (2015), no.~6,
  2385--2412.

\bibitem{HP14}
B.~Howard and G.~Pappas, \emph{On the supersingular locus of the {${\rm
  GU}(2,2)$} {S}himura variety}, Algebra Number Theory \textbf{8} (2014),
  no.~7, 1659--1699. \MR{3272278}

\bibitem{Lusztig76}
G.~Lusztig, \emph{{C}oxeter orbits and eigenspaces of {F}robenius}, Invent.
  Math. \textbf{38} (1976/77), no.~2, 101--159. \MR{453885}

\bibitem{PR08}
G.~Pappas and M.~Rapoport, \emph{Twisted loop groups and their affine flag
  varieties}, Adv. Math. \textbf{219} (2008), no.~1, 118--198, With an appendix
  by T. Haines and Rapoport. \MR{2435422}

\bibitem{RZ96}
M.~Rapoport and T.~Zink, \emph{Period spaces for {$p$}-divisible groups},
  Annals of Mathematics Studies, vol. 141, Princeton University Press,
  Princeton, NJ, 1996. \MR{1393439}

\bibitem{ShimadaJstrataI}
R.~Shimada, \emph{On {$\mathbb J$}-strata with {P}arahoric {S}tabilizers in
  {A}ffine {D}eligne-{L}usztig {V}arieties}, arXiv:2606.03062 (2026).

\bibitem{VW11}
I.~Vollaard and T.~Wedhorn, \emph{The supersingular locus of the {S}himura
  variety of {${\rm GU}(1,n-1)$} {II}}, Invent. Math. \textbf{184} (2011),
  no.~3, 591--627. \MR{2800696}

\bibitem{Zhu17}
X.~Zhu, \emph{Affine {G}rassmannians and the geometric {S}atake in mixed
  characteristic}, Ann. of Math. (2) \textbf{185} (2017), no.~2, 403--492.
  \MR{3612002}

\end{thebibliography}
\end{document}